\documentclass[preprint,12pt,times]{elsarticle}

\usepackage{amssymb}
\usepackage{amsmath}
\usepackage{amsthm}

\newtheorem{theorem}{Theorem}[section]

\newtheorem{lemma}[theorem]{Lemma}
\newtheorem{proposition}[theorem]{Proposition}
\newtheorem{question}[theorem]{Question}

\theoremstyle{definition}
\newtheorem{defn}[theorem]{Definition}
\theoremstyle{remark}

\numberwithin{equation}{section}
\usepackage[colorlinks, linkcolor=blue, anchorcolor=blue, citecolor=blue]{hyperref}
\usepackage{color}

\usepackage{geometry}
\usepackage{setspace}
\begin{document}

\begin{frontmatter}



\title{On the complex symmetry of composition operators induced by automorphisms on the Bergman space} 


\author{Yongxin Gao\fnref{label1}}
\ead{ygao@nankai.edu.cn}

\author{Xiaohe Hu\fnref{label2}}
\ead{huxiaohe@htu.edu.cn}


\author{Zicong Yang\fnref{label3}} 
\ead{zc25@hebut.edu.cn; zicongyang@126.com}

\author{Zehua Zhou\fnref{label4}}
\ead{zehuazhoumath@aliyun.com}

\affiliation[label1]{School of Mathematics and LPMC, Nankai University, Tianjin 300071, China}

\affiliation[label2]{School of Mathematics and Statistics, Henan Normal University, Xinxiang 453007, China}

\affiliation[label3]{Department of Mathematics, Hebei University of Technology, Tianjin 300401, China}

\affiliation[label4]{School of Mathematics, Tianjin University, Tianjin, 300354, China}

\begin{abstract}
In this paper, we resolve an open question concerning complex symmetric composition operators on the Bergman space $A^2(\mathbb{D})$. Using the joint essential spectrum, we prove that, for an automorphism $\varphi$ of $\mathbb{D}$, the composition operator $C_{\varphi}$ is complex symmetric on $A^2(\mathbb{D})$ if and only if the automorphism $\varphi$ is a rotation or an involution. 
\end{abstract}

%

\begin{keyword}
complex symmetry, composition operator, Bergman space
\MSC[2020] 30H20; 47B33

\end{keyword}

\end{frontmatter}


\section{Introduction}

Let $\mathbb{D}$ be the unit disk in the complex plane $\mathbb{C}$ and $H(\mathbb{D})$ be the space of analytic functions on $\mathbb{D}$. The Bergman space $A^2(\mathbb{D})$ consists of all functions $f\in H(\mathbb{D})$ satisfying 
\[
    \|f\|=\left(\int_{\mathbb{D}}|f(z)|^2\,{\rm d}A(z)\right)^{1/2}<\infty,
\]
where ${\rm d}A$ is the normalized area measure on $\mathbb{D}$. Let $S(\mathbb{D})$ denote the set of analytic self-maps of $\mathbb{D}$. Each $\varphi\in S(\mathbb{D})$ induces a bounded composition operator on $A^2(\mathbb{D})$, defined by 
\[
    C_{\varphi}f=f\circ\varphi.
\]

A bounded operator $T$ on a separate complex Hilbert space $\mathcal{H}$ is called complex symmetric if there exists a conjugation $\mathcal{C}$ such that $T=\mathcal{C}T^*\mathcal{C}$. In this case, $T$ is also called $\mathcal{C}$-symmetric. Here a {\it conjugation} is a conjugate-linear, isometric involution on $\mathcal{H}$. Precisely, $\mathcal{C}$ is called a conjugation on $\mathcal{H}$ if it satisfies the following conditions:
\begin{itemize}
\item[(i)] $\mathcal{C}(\lambda f+\mu g)=\overline{\lambda}\mathcal{C}f+\overline{\mu}\mathcal{C}g$ for all $f,g\in\mathcal{H}$ and $\lambda,\mu\in \mathbb{C}$;
\item[(ii)] $\langle \mathcal{C}f,\mathcal{C}g\rangle=\langle g,f\rangle$ for all $f, g\in\mathcal{H}$;
\item[(iii)] $\mathcal{C}^2=I$, the identity map on $\mathcal{H}$.
\end{itemize}
For background on complex symmetric operators, we refer the reader to \cite{GP2006, GP2007}.

The study of complex symmetric composition operators was initiated by Garcia and Hammond \cite{GH2014}, who posed the problem of characterizing all such operators on the Hardy space $H^2(\mathbb{D})$ and, more generally, on weighted Hardy spaces. Their work identified basic examples and prompted further investigations of complex symmetric composition and weighted composition operators on spaces of analytic functions; see, for example, \cite{HYZ2020, JKKL2014, N2014, WH2019}. A central question in this setting is how the complex symmetry of $C_{\varphi}$ is reflected in the properties of its inducing symbol $\varphi$.

For composition operators induced by automorphisms of $\mathbb{D}$, this question has been completely answered on $H^2(\mathbb{D})$. Bourdon and Noor \cite{BN2015} proved that complex symmetry of $C_{\varphi}$ requires $\varphi$ to have a fixed point in $\mathbb{D}$, thereby excluding hyperbolic and parabolic automorphisms. They also showed that an elliptic automorphism that is not a rotation cannot induce a complex symmetric composition operator if it has infinite order or finite order at least 4. The remaining case of order 3 was subsequently settled by Gao and Zhou \cite{GZ2020}, yielding the following characterization.

\begin{theorem}[\cite{GZ2020}]\label{theorem1.1}
Let $\varphi$ be an automorphism of $\mathbb{D}$. Then $C_{\varphi}$ is complex symmetric on $H^2(\mathbb{D})$ if and only if $\varphi$ is either a rotation or an involutive automorphism.
\end{theorem}

The Hardy space classification leads naturally to the corresponding problem on the Bergman space $A^2(\mathbb{D})$. Eklund, Lindstr${\rm \ddot{o}}$m, and Mleczko \cite{ELM2018} studied this problem on the classical Bergman space, and Severiano \cite{S2020} subsequently extended the results to weighted Bergman spaces. In particular, the following necessary condition reduces the automorphism case to elliptic symbols.

\begin{lemma}[\cite{ELM2018}]\label{lemma1.2}
Let $\varphi\in S(\mathbb{D})$. If $C_{\varphi}$ is complex symmetric on $A^2(\mathbb{D})$, then either $\varphi$ is an elliptic automorphism or its Denjoy-Wolff point lies in $\mathbb{D}$.
\end{lemma}

It is also known that an elliptic automorphism that is not a rotation cannot induce a complex symmetric composition operator on $A^2(\mathbb{D})$ if it has infinite order, see \cite{ELM2018}. For elliptic automorphisms of finite order that are not rotations, the following result excludes all orders at least 6.

\begin{lemma}[\cite{ELM2018}]\label{lemma1.3}
Suppose $\varphi$ is an elliptic automorphism of finite order $N\geq 6$. If $\varphi$ is not a rotation, then $C_{\varphi}$ is not complex symmetric on $A^2(\mathbb{D})$.
\end{lemma}

Since rotations and involutive automorphisms induce complex symmetric composition operators, the above results leave only the nonrotational elliptic automorphisms of order 3, 4, and 5 to be considered. These cases were posed as an open problem by Severiano \cite{S2020}. 

\begin{question}\label{question1.4}
Let $\varphi$ be an elliptic automorphism of $\mathbb{D}$ that is not a rotation and has order $N=3,4,5$. Is $C_{\varphi}$ complex symmetric on $A^2(\mathbb{D})$?
\end{question}

Theorem \ref{theorem1.1} suggests a negative answer. However, the Hardy space argument of Gao and Zhou \cite{GZ2020} relies on the isometric action of inner multipliers, which fails on $A^2(\mathbb{D})$. In the present paper, we solve the problem using the joint essential spectrum of $(C_{\varphi}^*C_{\varphi}, C_{\varphi}C_{\varphi}^*)$, and answer Question \ref{question1.4} in the negative, thereby completes the classification for automorphism symbols. The main result is stated as follows.
\vspace{2mm}

\noindent{\bf Main Result}. {\it Let $\varphi$ be an automorphism of $\mathbb{D}$. Then $C_{\varphi}$ is complex symmetric on $A^2(\mathbb{D})$ if and only if $\varphi$ is either a rotation or an involutive automorphism.}

\section{Preliminaries}

In this section, we recall some basic facts and present some auxiliary lemmas that will be used in the proof of the main result. 

Let $\mathcal{B}(H)$ be the algebra of bounded linear operators on a complex Hilbert space $H$ and $\mathcal{K}(H)$ be the ideal of compact operators on $\mathcal{H}$. The Calkin quotient algebra $\mathcal{B}(H)/\mathcal{K}(H)$ is denoted by $\mathcal{Q}(H)$. We write 
\[
    \pi: \mathcal{B}(H)\to \mathcal{Q}(H)
\]
for the quotient map and set $[T]=\pi(T)$ for simplicity. The joint spectrum and joint essential spectrum are defined as follows, see \cite{C1992} and \cite[p. 76]{Z1973}.

\begin{defn}\label{definition2.1}
Let $\mathbf{T}=(T_1,\ldots,T_n)$ be a commuting $n$-tuple of operators in $\mathcal{B}(H)$, and let $\mathcal{A}$ be the commutative unital Banach algebra generated by $T_1,\ldots, T_n$. The joint spectrum of $\mathbf{T}$ is 
\[
    \sigma(\mathbf{T}):=\sigma_{\mathcal{A}}(T_1,\ldots,T_n)=\left\{\big(\widehat{T}_1(M),\ldots,\widehat{T}_n(M)\big)\in\mathbb{C}^n:\,M\in M(\mathcal{A})\right\},
\]
where $\widehat{T}_i$ is the Gelfand transform of $T_i$, and $M(\mathcal{A})$ is the maximal ideal space of $\mathcal{A}$.
\end{defn}

\begin{defn}
Let $\mathbf{T}=(T_1,\ldots,T_n)$ be an $n$-tuple of operators in $\mathcal{B}(H)$ such that $\pi(T_1),\ldots,\pi(T_n)$ commute. The joint essential spectrum $\sigma_{e}(\mathbf{T})$ of $\mathbf{T}$ is defined by 
\[
    \sigma_{e}(\mathbf{T}):=\sigma(\pi(\mathbf{T})),
\]
where $\pi(\mathbf{T})=(\pi(T_1),\ldots,\pi(T_n))$.
\end{defn}

The following lemma plays an important role in our subsequent work.

\begin{lemma}\label{lemma2.3}
Suppose $T\in\mathcal{B}(H)$ is complex symmetric. Let $A=TT^*$ and $B=T^*T$. If $\pi(A)$ and $\pi(B)$ commute, then 
\[
    \sigma_{e}(A,B)=\left\{(y,x): (x,y)\in\sigma_{e}(A,B)\right\}.
\]
\end{lemma}

\begin{proof}
Since $T$ is complex symmetric, there exists a conjugation $\mathcal{C}$ such that $T=\mathcal{C}T^*\mathcal{C}$. Then $\mathcal{C}A\mathcal{C}=B$ and $\mathcal{C}B\mathcal{C}=A$. The map
\begin{equation*}
\gamma: \mathcal{B}(H)\to \mathcal{B}(H),\qquad \gamma(S)=\mathcal{C}S\mathcal{C},
\end{equation*}
is a conjugate-linear, multiplicative $*$-automorphism of $\mathcal{B}(H)$. Since $\gamma$ maps compact operators to compact operators and $\gamma^2=I$, it induces a well-defined conjugate-linear $*$-automorphism 
\[
    \Gamma: \mathcal{Q}(H)\to\mathcal{Q}(H),\quad \Gamma([S])=[\mathcal{C}S\mathcal{C}].
\]
In particular, $\Gamma([A])=[B]$ and $\Gamma([B])=[A]$.

Let $\mathcal{A}$ be the unital $C^*$-algebra generated by $[A]$ and $[B]$ in $\mathcal{Q}(H)$. Since $[A]$ and $[B]$ are commuting and self-adjoint, $\mathcal{A}$ is commutative. Moreover, $\Gamma(\mathcal{A})=\mathcal{A}$, because $\Gamma$ fixes the identity and interchanges $[A]$ and $[B]$.

For any $(x,y)\in\sigma_{e}(A,B)$, there exists a nonzero multiplicative linear functional $F$ on $\mathcal{A}$ such that
\[
    F([A])=x,\qquad F([B])=y.
\]
Since $[A]$ and $[B]$ are self-adjoint, $x,y\in \mathbb{R}$. Define
\[
    \widetilde{F}([S])=\overline{F(\Gamma([S]))}, \quad [S]\in\mathcal{A}.
\]
One can check that $\widetilde{F}$ is also a nonzero multiplicative linear functional on $\mathcal{A}$ and 
\[
    \widetilde{F}([A])=\overline{F([B])}=y,\quad \widetilde{F}([B])=\overline{F([A])}=x.
\]
Therefore we deduce that $(y,x)\in \sigma_{e}(A,B)$. The proof is complete.
\end{proof}

Next we recall some basic facts concerning Toeplitz operators with continuous symbols on Bergman spaces. For any $f\in C(\overline{\mathbb{D}})$, let $T_f$ be the Toeplitz operator on $A^2(\mathbb{D})$ with symbol $f$, and let $\mathcal{T}(A^2)$ be $C^*$-algebra generated by these operators. The commutator ideal of $\mathcal{T}(A^2)$ is the smallest norm closed two sided ideal of $\mathcal{T}(A^2)$ containing $\{TS-ST: T,S\in\mathcal{T}(A^2)\}$. The following lemmas follow from Proposition 8 and Theorem 9 in \cite{ACM1982}.

\begin{lemma}[\cite{ACM1982}]\label{lemma2.4}
Let $f,g\in C(\overline{\mathbb{D}})$. Then $T_{fg}-T_{f}T_g$ and $T_{f}T_{g}-T_{g}T_f$ are compact operators.
\end{lemma}

\begin{lemma}[\cite{ACM1982}]\label{lemma2.5}
The commutator ideal of $\mathcal{T}(A^2)$ is $\mathcal{K}(A^2)$. Furthermore, $\mathcal{T}(A^2)/\mathcal{K}(A^2)$ and $C(\partial\mathbb{D})$ are isometrically isomorphic $C^*$-algebras with an isomorphism that maps $T_f+\mathcal{K}(A^2)$ to $f\big|_{\partial\mathbb{D}}$ for each $f\in C(\overline{\mathbb{D}})$.
\end{lemma}

We now characterize the joint essential spectrum of $C_{\varphi}^*C_{\varphi}$ and $C_{\varphi}C_{\varphi}^*$ on $A^2(\mathbb{D})$ when $\varphi$ is an automorphism of $\mathbb{D}$.

\begin{lemma}\label{lemma2.6}
Let $\varphi$ be an automorphism of $\mathbb{D}$. On the Bergman space $A^2(\mathbb{D})$, the joint essential spectrum of $(C_{\varphi}^*C_{\varphi}, C_{\varphi}C_{\varphi}^*)$ is given by 
\[
    \sigma_{e}(C_{\varphi}^*C_{\varphi}, C_{\varphi}C_{\varphi}^*)=\left\{\left(\big|(\varphi^{-1})'(\xi)\big|^2, \frac{1}{|\varphi'(\xi)|^2}\right):\,|\xi|=1\right\}.
\]
\end{lemma}

\begin{proof}
Define $U_{\varphi}=M_{\varphi'}C_{\varphi}$, where $M_{\varphi'}$ denotes multiplication by $\varphi'$. A direct calculation shows that $U_{\varphi}$ is an isometry on $A^2(\mathbb{D})$ and $U_{\varphi^{-1}}U_{\varphi}=U_{\varphi}U_{\varphi^{-1}}=I$. Thus $U_{\varphi}$ is unitary. Set $g=1/\varphi'$. Then $g\in C(\overline{\mathbb{D}})$ and $C_{\varphi}=M_gU_{\varphi}$.

For $h\in C(\overline{D})$ and $f_1, f_2\in A^2(\mathbb{D})$, a change of variables gives
\begin{equation*}
\begin{split}
\langle U_{\varphi}^*T_hU_{\varphi}f_1,\,f_2\rangle&=\int_{\mathbb{D}}h(z)|\varphi'(z)|^2f_1(\varphi(z)) \overline{f_2(\varphi(z))}\,{\rm d}A(z)\\
&=\int_{\mathbb{D}}h(\varphi^{-1}(w))f_1(w)\overline{f_2(w)}\,{\rm d}A(w)\\
&=\langle T_{h\circ\varphi^{-1}}f_1,\,f_2\rangle.
\end{split}
\end{equation*}
Hence, $U_{\varphi}^*T_hU_{\varphi}=T_{h\circ\varphi^{-1}}$. It follows that
\begin{equation}\label{equa2.1}
C_{\varphi}^*C_{\varphi}=U_{\varphi}^*T_{|g|^2}U_{\varphi}=T_{|g|^2\circ\varphi^{-1}}=T_{|(\varphi^{-1})'|^2}.
\end{equation}

On the other hand, the unitarity of $U_{\varphi}$ gives 
\begin{equation*}
C_{\varphi}C_{\varphi}^*=M_gU_{\varphi}U_{\varphi}^*M_g^{*}=M_gM_{g}^{*}=T_gT_{\overline{g}}.
\end{equation*}
By Lemma \ref{lemma2.4}, $T_gT_{\overline{g}}-T_{|g|^2}$ is compact. Consequently,
\begin{equation}\label{equa2.2}
\pi(C_{\varphi}C_{\varphi}^*)=\pi(T_{|g|^2})=\pi(T_{1/|\varphi'|^2}).
\end{equation}

Combining \eqref{equa2.1}, \eqref{equa2.2} and Lemma \ref{lemma2.5}, we obtain
\begin{equation*}
\begin{split}
\sigma_{e}(C_{\varphi}^*C_{\varphi}, C_{\varphi}C_{\varphi}^*)&=\sigma\left(\pi\big(T_{|(\varphi^{-1})'|^2}\big),\pi\big(T_{1/|\varphi'|^2}\big)\right)\\
&=\sigma\left(\big|(\varphi^{-1})'\big|^2\Big|_{\partial\mathbb{D}},\frac{1}{|\varphi'|^2}\Big|_{\partial\mathbb{D}}\right)\\
&=\left\{\left(|(\varphi^{-1})'(\xi)|^2,\frac{1}{|\varphi'(\xi)|^2}\right):\,\xi\in\partial\mathbb{D}\right\}.
\end{split}
\end{equation*}
The proof is now complete.
\end{proof}

For each $a\in\mathbb{D}$, let $\varphi_{a}(z)=\frac{a-z}{1-\overline{a}z}$ be the involutive automorphism of $\mathbb{D}$ that interchanges $0$ and $a$. By Lemma \ref{lemma1.2}, it suffices to consider composition operators induced by elliptic automorphisms of $\mathbb{D}$. Let $p\in\mathbb{D}$ be a fixed point of $\varphi$. Since $\varphi_p\circ\varphi\circ\varphi_p(0)=0$, the Schwarz lemma gives
\[
    \varphi(z)=\varphi_p(\lambda\varphi_p(z)),\quad z\in\mathbb{D},
\]
for some $\lambda\in\partial\mathbb{D}$.

If $p=0$, then $\varphi$ is a rotation. The case $\lambda=1$ and $\lambda=-1$ yield the identity and an involutive automorphism, respectively. Since composition operators induced by rotations and involutive automorphisms are complex symmetric on $A^2(\mathbb{D})$, it remains to consider 
\[
    p\in\mathbb{D}\backslash\{0\}, \quad \lambda\in\partial\mathbb{D}\backslash\{-1,1\}.
\]
Since complex symmetry is invariant under unitary equivalence, a suitable rotation of $\mathbb{D}$ allows us to assume $p=t\in (0,1)$. Moreover, since $C_{\varphi}^{-1}=C_{\varphi^{-1}}$ and complex symmetry is preserved under taking inverses, we may replace $\varphi$ by $\varphi^{-1}$, if necessary, and write $\lambda={\rm e}^{i\delta}$ with $\delta\in (0,\pi)$. Thus, in what follows, we consider automorphisms of the form
\begin{equation}\label{equa2.3}
\varphi(z)=\varphi_t({\rm e}^{i\delta}\varphi_t(z)),\quad t\in (0,1),\,\,\delta\in(0,\pi).
\end{equation}
For automorphisms of this form, by using Lemma \ref{lemma2.6}, we can derive an explicit formula for the joint essential spectrum of $(C_{\varphi}^*C_{\varphi}, C_{\varphi}C_{\varphi}^*)$.

\begin{proposition}\label{proposition2.7}
Let $\varphi$ be of the form \eqref{equa2.3}. Define
\[
    F(\theta)=\frac{|1-t{\rm e}^{i\theta}|^4}{|1-t{\rm e}^{i(\theta-\delta)}|^4},\quad \theta\in\mathbb{R}.
\]
Then
\begin{equation*}
\sigma_{e}(C_{\varphi}^*C_{\varphi}, C_{\varphi}C_{\varphi}^*)=\left\{\big(F(\theta), F(\theta+\delta)\big):\,\theta\in\mathbb{R}\right\}.
\end{equation*}
\end{proposition}

\begin{proof}
For $\xi\in\partial\mathbb{D}$, write $\eta=\varphi_t(\xi)={\rm e}^{i\theta}$. A direct calculation gives
\begin{equation*}
\varphi_t'(z)=-\frac{1-t^2}{(1-tz)^2},\qquad 1-t\varphi_t(z)=\frac{1-t^2}{1-tz}.
\end{equation*}
Since $\varphi_t$ is an involution, we have $\xi=\varphi_t(\eta)$ and $|1-t\xi|=\frac{1-t^2}{|1-t\eta|}$.
Put $\lambda={\rm e}^{i\delta}$, then 
\begin{equation*}
\begin{split}
\varphi'(\xi)=\varphi_t'(\lambda\eta)\lambda\varphi_t'(\xi),
\end{split}
\end{equation*}
and hence
\begin{equation*}
|\varphi'(\xi)|^2=\frac{(1-t^2)^4}{|1-t\lambda\eta|^4|1-t\xi|^4}=\frac{|1-t\eta|^4}{|1-t\lambda\eta|^4}
\end{equation*}

On the other hand, since $\varphi_t^{-1}=\varphi_t$, the inverse of $\varphi$ is given by 
\[
    \varphi^{-1}(z)=\varphi_t(\lambda^{-1}\varphi_t(z)).
\]
The same calculation with $\lambda$ replaced by $\lambda^{-1}$ yields
\begin{equation*}
|(\varphi^{-1})'(\xi)|^2=\frac{|1-t\eta|^4}{|1-t\lambda^{-1}\eta|^4}=\frac{|1-t{\rm e}^{i\theta}|^4}{|1-t{\rm e}^{i(\theta-\delta)}|^4}=F(\theta).
\end{equation*}
We also have
\begin{equation*}
\frac{1}{|\varphi'(\xi)|^2}=\frac{|1-t\lambda\eta|^4}{|1-t\eta|^4}=\frac{|1-t{\rm e}^{i(\theta+\delta)}|^4}{|1-t{\rm e}^{i\theta}|^4}=F(\theta+\delta).
\end{equation*}
Since $\varphi_t$ maps $\partial\mathbb{D}$ bijectively onto itself, by Lemma \ref{lemma2.6}, we obtain
\begin{equation*}
\begin{split}
\sigma_{e}(C_{\varphi}^*C_{\varphi}, C_{\varphi}C_{\varphi}^*)&=\left\{\left(|(\varphi^{-1})'(\xi)|^2,\frac{1}{|\varphi'(\xi)|^2}\right): \,\xi\in\partial\mathbb{D}\right\}\\
&=\left\{\big(F(\theta), F(\theta+\delta)\big):\,\theta\in\mathbb{R}\right\}.
\end{split}
\end{equation*}
This completes the proof.
\end{proof}

\section{Proof of the main result}

In this section, we present the proof of the main result. Before that, we first establish a property of an auxiliary periodic function.

\begin{lemma}\label{lemma3.1}
Let $0<r<1$ and $0<\delta<\pi$. Define 
\[
    H(x)=1-r\cos x,\qquad F(x)=\frac{H(x)}{H(x-\delta)}.
\]
Then $F(x)$ has a unique maximum point $x_0$ modulo $2\pi$, and $F(x_0+\delta)\neq F(x_0-\delta)$.
\end{lemma}

\begin{proof}
Let $F'(x)=0$, then 
\begin{equation}\label{equa3.1}
H'(x)H(x-\delta)-H(x)H'(x-\delta)=0.
\end{equation}
Since $H'(x)=r\sin x$, \eqref{equa3.1} yields that
\[
    \sin x\cdot (1-r\cos(x-\delta))=(1-r\cos x)\cdot \sin(x-\delta),
\]
which simplifies to
\begin{equation}\label{equa3.2}
\sin x-\sin(x-\delta)=r\sin\delta.
\end{equation}
Let $\delta=2\alpha$, where $\alpha\in (0,\pi/2)$. By direct calculations, equation \eqref{equa3.2} becomes
\[
    2\cos(x-\alpha)\,\sin\alpha=2r\sin\alpha\,\cos\alpha.
\]
Consequently, 
\begin{equation}\label{equa3.3}
\cos(x-\alpha)=r\cos\alpha.
\end{equation}
Set $u=\arccos(r\cos\alpha)$, since $0<r\cos\alpha<1$, we have $0<u<\pi/2$. It follows from \eqref{equa3.3} that the only critical points of $F$, modulo $2\pi$, are $\alpha+u$ and $\alpha-u$.

Notice that
\begin{equation*}
\begin{split}
H(\alpha+u)-H(u-\alpha)&=H(\alpha+u)-H(\alpha-u)\\
&=r\big[\cos(u-\alpha)-\cos(u+\alpha)\big]=2r\sin u \sin \alpha>0.
\end{split}
\end{equation*}
Therefore, 
\[
    F(\alpha+u)=\frac{H(\alpha+u)}{H(\alpha+u-\delta)}=\frac{H(\alpha+u)}{H(u-\alpha)}>1,
\]
and 
\[
    F(\alpha-u)=\frac{H(\alpha-u)}{H(\alpha-u-\delta)}=\frac{H(u-\alpha)}{H(u+\alpha)}<1.
\]
Thus we deduce that $F$ attains its unique maximum (modulo $2\pi$) at $x_0=\alpha+u$.

It remains to prove that $F(x_0+\delta)\neq F(x_0-\delta)$. Since $\delta=2\alpha$, we have
\[
    F(x_0+\delta)=F(u+3\alpha), \quad F(x_0-\delta)=F(u-\alpha).
\]
Suppose, to the contrary, that these two values are equal. Then
\begin{equation*}
\frac{H(u+3\alpha)}{H(u+3\alpha-\delta)}=\frac{H(u-\alpha)}{H(u-\alpha-\delta)},
\end{equation*}
which yields 
\begin{equation}\label{equa3.4}
H(u+3\alpha)H(u-3\alpha)-H(u-\alpha)H(u+\alpha)=0.
\end{equation}
A direct computation gives
\begin{equation}\label{equa3.5}
\begin{split}
&\quad H(u+3\alpha)H(u-3\alpha)-H(u-\alpha)H(u+\alpha)\\
&=\big[1-r\cos(u+3\alpha)\big]\big[1-r\cos(u-3\alpha)\big]-\big[1-r\cos(u+\alpha)\big]\big[1-r\cos(u-\alpha)\big]\\
&=2r\cos u(\cos \alpha-\cos 3\alpha)+r^2(\sin^2\alpha-\sin^23\alpha).
\end{split}
\end{equation}
Recalling that $\cos u=r\cos\alpha$ and using
\[
    \sin^2\alpha-\sin^23\alpha=-(\cos\alpha-\cos 3\alpha)(\cos\alpha+\cos 3\alpha),
\]
we obtain
\begin{equation*}
H(u+3\alpha)H(u-3\alpha)-H(u-\alpha)H(u+\alpha)=r^2(\cos\alpha-\cos 3\alpha)^2>0,
\end{equation*}
since $0<\alpha<\pi/2$. This contradicts \eqref{equa3.4}. Hence $F(x_0+\delta)\neq F(x_0-\delta)$.
\end{proof}

Now we are ready to answer Question \ref{question1.4}.

\begin{theorem}\label{theorem3.2}
Let $\varphi$ be of the form \eqref{equa2.3}, i.e.
\[
\varphi(z)=\varphi_t({\rm e}^{i\delta}\varphi_t(z)), \quad t\in (0,1), \,\, \delta\in (0,\pi).
\]
Then $C_{\varphi}$ is not complex symmetric on $A^2(\mathbb{D})$.
\end{theorem}

\begin{proof}
Suppose, towards a contradiction, that $C_{\varphi}$ is complex symmetric. By Lemma \ref{lemma2.4} and the proof of Lemma \ref{lemma2.6}, we know that $\pi(C_{\varphi}^*C_{\varphi})$ and $\pi(C_{\varphi}C_{\varphi}^*)$ commute. Hence by Lemma \ref{lemma2.3} and Proposition \ref{proposition2.7}, we obtain
\begin{equation}\label{equa3.6}
\begin{split}
\sigma_{e}(C_{\varphi}^*C_{\varphi}, C_{\varphi}C_{\varphi}^*)&=\Big\{\big(F(\theta), F(\theta+\delta)\big): \theta\in\mathbb{R}\Big\}\\
&=\Big\{\big(F(\theta+\delta), F(\theta)\big): \theta\in\mathbb{R}\Big\},
\end{split}
\end{equation}
where 
$$F(\theta)=\frac{|1-t{\rm e}^{i\theta}|^4}{|1-t{\rm e}^{i(\theta-\delta)}|^4}.$$

Set $r=2t/(1+t^2)\in (0,1)$ and $H(\theta)=1-r\cos\theta$. Since
\[
    |1-t{\rm e}^{i\theta}|^2=1+t^2-2t\cos\theta=(1+t^2)H(\theta),
\]
we get 
\begin{equation*}
    F(\theta)=\left(\frac{H(\theta)}{H(\theta-\delta)}\right)^2.
\end{equation*}
Lemma \ref{lemma3.1} shows that $F(\theta)$ has a unique maximum point $\theta_0$ modulo $2\pi$, and 
\begin{equation}\label{equa3.7}
F(\theta_0+\delta)\neq F(\theta_0-\delta).
\end{equation}
Clearly, $(F(\theta_0), F(\theta_0+\delta))\in \sigma_e(C_{\varphi}^*C_{\varphi}, C_{\varphi}C_{\varphi}^*)$.
By \eqref{equa3.6}, there exists $\theta_1\in\mathbb{R}$ such that
 \[
     F(\theta_1+\delta)=F(\theta_0),\quad F(\theta_1)=F(\theta_0+\delta).
 \]
The uniqueness of $\theta_0$ modulo $2\pi$ implies that $\theta_1+\delta=\theta_0+2k\pi$ for some $k\in\mathbb{Z}$. Then we obtain
\begin{equation*}
F(\theta_1)=F(\theta_0-\delta+2k\pi)=F(\theta_0-\delta)=F(\theta_0+\delta),
\end{equation*}
which contradicts \eqref{equa3.7}. Therefore, $C_{\varphi}$ is not complex symmetric on $A^2(\mathbb{D})$.
\end{proof}

Our main result follows readily from Lemma \ref{lemma1.2} and Theorem \ref{theorem3.2}.

\vspace{3mm}


\noindent{\bf Acknowledgment}
Hu was supported in part by the National Natural Science Foundation of China (Grant No. 12501158) and Henan Postdoctoral Foundation (Grant No. HN2026015). Yang was supported in part by the National Natural Science Foundation of China (Grant No. 12501103). Zhou was supported in part by the National Natural Science Foundation of China (Grant No. 12571088).\\

\noindent{\bf Declaration}
The authors declare that they have no conflicts of interest. No data was used for the research described in this article.




\end{document}